\documentclass[letterpaper,12pt]{article}
\usepackage[utf8]{inputenc}
\usepackage{palatino,mathrsfs}
\usepackage[mathcal]{euler}
\usepackage{microtype}
\usepackage{amsmath,amsthm,amsfonts,amssymb,latexsym,mathtools}
\usepackage{enumitem}
\usepackage{xcolor}
\usepackage[colorlinks=true,linkcolor=blue,citecolor=blue,urlcolor=blue]{hyperref}
\usepackage[backend=biber,style=alphabetic,maxbibnames=99,doi=false,url=false]{biblatex}
\renewbibmacro*{in:}{%
  \ifentrytype{article}
    {}
    {\bibstring{in}%
     \printunit{\intitlepunct}}}
\numberwithin{equation}{subsection}

\DeclareFieldFormat[article,misc,unpublished,incollection,inproceedings]{title}{\mkbibemph{#1}}

\newtheorem*{theorem*}{Theorem}

\newtheorem*{proposition*}{Proposition}

\newtheorem*{lemma*}{Lemma}

\newtheorem*{corollary*}{Corollary}

\newtheorem*{claim*}{Claim}
\theoremstyle{definition}

\newtheorem*{definition*}{Definition}

\newtheorem*{example*}{Example}

\newtheorem*{remark*}{Remark}

\newcommand{\R}{\mathbb R}
\newcommand{\C}{\mathbb C}
\newcommand{\Z}{\mathbb Z}
\newcommand{\N}{\mathbb N}
\newcommand{\A}{\mathbb A}
\newcommand{\cD}{\mathcal D}
\newcommand{\cO}{\mathcal O}
\newcommand{\cU}{\mathcal U}
\newcommand{\calV}{\mathcal V}
\newcommand{\fg}{\mathfrak g}

\newcommand{\fl}{\mathfrak l}
\newcommand{\fs}{\mathfrak s}

\newcommand{\gfb}{\boldsymbol{\mathfrak g}}
\newcommand{\cfb}{\boldsymbol{\mathfrak c}}

\newcommand{\kfb}{\boldsymbol{\mathfrak k}}
\newcommand{\pfb}{\boldsymbol{\mathfrak p}}
\newcommand{\Gfb}{\boldsymbol G}
\newcommand{\Id}{\mathbb I}

\DeclareMathOperator{\Cent}{Cent}
\DeclareMathOperator{\Norm}{Norm}
\DeclareMathOperator{\QNorm}{QNorm}
\DeclareMathOperator{\Span}{Span}

\DeclareMathOperator{\Stab}{Stab}

\title{The Cartan--Schr\"odinger family of Lie algebras}
\author{Joseph Bernstein\thanks{School of Mathematical Sciences, Tel Aviv University, Tel Aviv 6997801, Israel.}\and Eyal Subag\thanks{Department of Mathematics, Bar-Ilan University, Ramat-Gan 5290002, Israel.}}
\date{\today}

\begin{document}

\maketitle

\begin{abstract}
Recently, the authors introduced a new model for the $n$-dimensional hydrogen atom.  In that model the Hilbert space
is the $L^2$-space of the null cone $C(\R)$ of an $(n+1)$-dimensional Lorentzian quadratic space.  A canonical Schwartz space $\mathcal{S}c$ of functions  on $C(\R)$ is defined, together with an action on $\mathcal{S}c$  of  the algebra $\mathcal{D}(C)$ of complex algebraic differential operators on $C(\R)$. The usual Schr\"odinger operator is replaced by the Schr\"odinger family, which is a one-parameter family $S:\C\longrightarrow \mathcal{D}(C)$
of algebraic differential operators on the cone.
In this paper we analyze algebraic properties of this family. We characterize it in Lie-theoretic terms and use it to construct algebraic families of Lie algebras, which we then use to study the symmetries of $S$. The simplest of these is the Cartan--Schr\"odinger family, whose real fibers interpolate between the split and the compact Cartan subalgebras of $\mathfrak{sl}_2(\R)$. In particular, we show that one of these families gives an intrinsic algebraic description of the hidden symmetries of the $n$-dimensional hydrogen atom studied by physicists.
\end{abstract}


\tableofcontents

\section{Introduction}
 \subsection{Emergence of the Schr\"odinger family}
 Recently, a new model for the quantum mechanics of the hydrogen atom was introduced  \cite{bernstein2026hydrogen}. In that model one starts with a Lorentzian quadratic space of even dimension $n+1$ (with $n>2$) and considers the null cone $C$ of its complexification, which is a singular complex affine algebraic variety.    The canonical  real form $C(\R)$ of the  cone $C$ serves as the configuration space of the model.  The algebra $\mathcal{D}(C)$ of algebraic differential operators on the cone encodes many  symmetries of the system.  In addition, the Schr\"odinger operator of the usual  model in physics is replaced by the Schr\"odinger family \[\lambda\longmapsto S_{\kappa}(\lambda)\in \mathcal{D}(C), \quad \lambda \in \C,\] which is a one-parameter  family     of differential operators on  $C$. Here $\kappa$ is a   real number corresponding to the coupling constant of the Coulomb potential in the usual  model.

The Hilbert space of the model, $L^2(C(\R))$, consists of square-integrable functions on the real cone. The algebra $\mathcal{D}(C)$ acts on a canonical dense subspace $\mathcal{S}c$ of $L^2(C(\R))$, which we call the Schwartz space. The cone $C(\R)$ has two canonical pieces: its upper half  $C_+(\R)$, and its lower half $C_-(\R)$. This induces a decomposition of the Schwartz space $\mathcal{S}c=\mathcal{S}c_+\oplus \mathcal{S}c_-$. 

When the Lorentzian quadratic space is four-dimensional, the model corresponds to the usual hydrogen atom. In that case, the spectrum of the  Schr\"odinger operator can be recovered from the Schr\"odinger family $S_{\kappa}$:  it consists of those   parameters $\lambda$ for which the equation $S_{\kappa}(\lambda)u=0$ has a nonzero solution $u$ in the space of tempered distributions on $C_+(\R)$, which is a natural completion of the Schwartz space $\mathcal{S}c_+$.
\subsection{Aim and main results}  
As explained above, the Schr\"odinger family originally appeared as a key ingredient in a model of a physical system, but we believe that it has mathematical significance independent of this physical application.

In this paper we study algebraic properties of
the Schr\"odinger family. We characterize it and show that the theory of algebraic families of Lie algebras is well suited to describing the Schr\"odinger family and its symmetries. This includes an intrinsic algebraic description of the hidden symmetries of the $n$-dimensional hydrogen atom.

We now describe our main results. Recall that for every $n\in \N$ there is an $n$-dimensional version of the hydrogen atom system with its Schr\"odinger operator and with $\R^n\setminus \{0\}$ as its configuration space. The physical hydrogen atom corresponds to $n=3$.

Similarly, the construction of the Schr\"odinger family inside $\mathcal{D}(C)$ makes sense for a Lorentzian quadratic space $(\calV,q)$ of any dimension at least two.\footnote{In \cite{bernstein2026hydrogen} the dimension was assumed to be even, but this assumption is needed only for the existence of the minimal representation of $O(n+1,2)$, and not for the construction of the Schr\"odinger family.} For every $n\in \N$, the Schr\"odinger operator of the $n$-dimensional hydrogen atom corresponds to the Schr\"odinger family of an $(n+1)$-dimensional Lorentzian quadratic space.

We now describe the construction of the Schr\"odinger family.  Fix a pointed Lorentzian quadratic space $(\calV,q,w)$ of dimension $n+1$ with $n\geq 2$; that is, $q$ is a quadratic form of signature $(n,1)$ on the real vector space $\calV$, and $w\in\calV^*$ is a linear functional of norm $-1$ with respect to the dual quadratic form.   We denote the complexification of $(\calV,q)$  by $(V,Q)$ and let
\[
   C=\{v\in V:Q(v)=0\}
\]
be the corresponding complex cone.  The algebra $\cD(C)$ of algebraic differential operators on $C$ contains a distinguished Lie algebra $\fs$, isomorphic to $\mathfrak{so}(n+3,\C)$, which generates $\cD(C)$ as an associative algebra.  The functional $w$ determines a canonical  $\mathfrak{sl}_2$-triple $\{e,h,f\}$ in $\fs$. We denote  the complex  span of the triple, which is isomorphic to $\mathfrak{sl}_2(\C)$,   by $\mathfrak{l}$.

 A key ingredient of the model  in \cite{bernstein2026hydrogen} is the \emph{Schr\"odinger family}
\[
   S_\kappa(\lambda)
       =\kappa-i\bigl(\lambda\,e+f\bigr),
       \qquad \lambda\in\C.
\]
It is a one-parameter family of differential operators on the cone, taking values in $\C\oplus \fl$.

The  algebra $\cD(C)$ acts on the Hilbert space $L^2(C(\R))$ and this action defines a $*$-involution on $\cD(C)$. Its negative, that is $d\longmapsto -d^*$,  defines an 
antiholomorphic involution $\sigma$ of
the Lie algebra $\fs$. The corresponding real form $\fs^{\sigma}$ is isomorphic to $\mathfrak{so}(n+1,2)$. The subalgebra $\fl$ is stable under $\sigma$, and its fixed-point subalgebra $\fl^{\sigma}$ is isomorphic to $\mathfrak{sl}_2(\R)$. In addition, the $\mathfrak{sl}_2$-triple determines a complex-linear involution $\theta$ of $\fl$ that commutes with $\sigma$ and restricts to a Cartan involution of $\fl^{\sigma}$.

Our first result characterizes the Schr\"odinger family $S_{\kappa}$. We prove that $S_{\kappa}-\kappa$ is the unique algebraic morphism $\A^1_\C\to\mathfrak{l}$ that satisfies two functional equations with respect to $\theta$ and $\sigma$ and a normalization at $\lambda=0$; see Theorem~\ref{prop:characterization} for the precise statement.

Note that the map 
\[\lambda\longmapsto S_{\kappa}(\lambda)-\kappa=S_{0}(\lambda), \quad \lambda \in \C,\]
takes values in $\fl\cong \mathfrak{sl}_2(\C)$,   and its image is a well-known Kostant slice in $\fl$; see, for example, \cite{Kostant1959,Kostant1963}.

We then change perspective and work within the framework of algebraic families of complex Lie algebras over $\mathbb{A}^1_{\C}$. We describe such a family by its space of global sections, which is a Lie algebra over the polynomial ring $\C[t]$. We denote by $\fs[t]:=\C[t]\otimes_{\C}\fs$ the constant family with fiber $\fs$, and by $\fl[t]:=\C[t]\otimes_{\C}\fl$ its constant subfamily with fiber $\fl$. The antiholomorphic  involution $\sigma$ of $\fs$ extends to an antiholomorphic  
involution $\boldsymbol{\sigma}$ of $\mathfrak{s}[t]$.
We regard the Schr\"odinger family $S_\kappa$ as an element $S_\kappa(t)$ of $\C[t]\oplus\fl[t]$, and we let $\cfb(\kappa)$ be the $\C[t]$-submodule generated by $S_\kappa(t)$. This is an algebraic family of complex Lie algebras, which we call the \emph{Cartan--Schr\"odinger family}.  For $\kappa=0$ we write $\cfb$ instead of $\cfb(0)$.  It is a $\boldsymbol{\sigma}$-stable  subfamily of $\fl[t]$. Using the standard matrix realization of $\fl$, we identify  the family $\fl[t]$ with  $\mathfrak{sl}_2(\C[t])$, and in this realization     the family $\cfb$ is generated over $\C[t]$ by
\[
   \begin{pmatrix}0&t\\ 1&0\end{pmatrix}.
\]
Its real form is generated over $\R[t]$ by the same matrix.  Consequently, the fiber of the real form over $t\in\R$ is a split Cartan subalgebra of $\mathfrak{sl}_2(\R)$ for $t>0$, a compact Cartan subalgebra for $t<0$, and a line spanned by a nilpotent element for $t=0$; see Lemma~\ref{s423}.
This explains how the Cartan--Schr\"odinger family relates different Cartan subalgebras of $\mathfrak{sl}_2(\R)$. This feature was used implicitly in the calculation of the spectrum of the Schr\"odinger family in the minimal representation of $O(4,2)$ in \cite{bernstein2026hydrogen}.   

In Proposition~\ref{s424} we prove that  $\cfb$ is the Lie algebra of the algebraic family of subgroups of $SL_2(\C)$ preserving the symmetric bilinear forms represented by
\[
   J(t)=\begin{pmatrix}1&0\\0&-t\end{pmatrix}.
\]
This is the simplest example of the algebraic families associated with commuting involutions constructed in \cite{Bar2017}.

Our next result relates the Cartan--Schr\"odinger family to hidden symmetries of the $n$-dimensional hydrogen atom. Let $\fg$ be a complex Lie algebra and $\mathfrak{m}$ a Lie subalgebra of $\fg$. Consider the solution functor 
\[\operatorname{Sol}_{\mathfrak m}:\boldsymbol{M}(\fg)\longrightarrow  \operatorname{Vec}_{\mathbb{C}}\]
that assigns to a $\fg$-module $X$ the subspace of $X$ consisting of all vectors annihilated by $\mathfrak{m}$.
We are interested in  hidden symmetries of the solution functor, namely, complex Lie algebras $\mathfrak{h}$ together with a morphism of Lie algebras
\[\rho:\mathfrak h\longrightarrow \operatorname{End}(\operatorname{Sol}_{\mathfrak m}).\]
The quotient $\QNorm_{\fg}(\mathfrak{m})=\Norm_{\fg}(\mathfrak{m})/\mathfrak{m}$ of the normalizer of $\mathfrak{m}$ in $\fg$ by $\mathfrak{m}$ is a hidden symmetry that we call the \emph{standard hidden symmetry}. 

All of this can be adapted to the case in which the base field $\C$ is replaced by a commutative ring $R$. We shall consider the case $R=\C[t]$, in which the hidden symmetries of interest are algebraic families of complex Lie algebras acting $\C[t]$-linearly on the solution functor. 

For the Cartan--Schr\"odinger family
$\cfb$, regarded as a Lie subalgebra of $\fs[t]$ over $\C[t]$,
we prove that the normalizer coincides with the centralizer $\Cent_{\fs[t]}(\cfb)$.
  We show that this centralizer has a canonical decomposition 
\[
   \Cent_{\fs[t]}(\cfb)=\cfb\oplus \gfb_n^C ,
\]
where $\gfb_n^C$ is an algebraic family of complex Lie algebras, characterized as the unique complement of $\cfb$ that is stable under the
stabilizer $K$ of $w$ in $O(Q)$.  
It follows that the composition
\[
   \gfb_n^C\lhook\joinrel\longrightarrow
   \Cent_{\fs[t]}(\cfb)\longrightarrow
   \Cent_{\fs[t]}(\cfb)/\cfb=\QNorm_{\mathfrak{s}[t]}(\cfb)
\]
is a canonical isomorphism of algebraic families of complex Lie algebras;
see Theorem~\ref{s51}. Hence the algebraic family $\gfb_n^C$ is canonically isomorphic to the standard hidden symmetry $\QNorm_{\mathfrak{s}[t]}(\cfb)$ of $\cfb\subseteq\fs[t]$.

 In addition, we prove  that $\cfb$ and $\cfb\oplus\gfb_n^C$ are mutual centralizers in $\fs[t]$; see Theorem~\ref{subsec:centralizer-theorem}.
This is reminiscent of Howe's reductive dual pairs \cite{Howe1989}.

By Proposition~\ref{s541}, the family $\gfb_n^C$ is stable under the antiholomorphic involution $\boldsymbol{\sigma}$ of $\fs[t]$. The fibers of the pair of  families of real Lie algebras $\left((\cfb)^{\boldsymbol{\sigma}},(\gfb_n^{C})^{\boldsymbol{\sigma}}\right)$   satisfy
\[
  \left((\cfb)^{\boldsymbol{\sigma}}|_t,(\gfb_n^{C})^{\boldsymbol{\sigma}}|_t\right)\cong
   \begin{cases}
      \left(\mathfrak{so}(1,1),\mathfrak{so}(n,1)\right),&t>0,\\
      \left(\R,\mathfrak{so}(n)\ltimes\R^n\right),&t=0,\\
      \left(\mathfrak{so}(2),\mathfrak{so}(n+1)\right),&t<0.
   \end{cases}
\]

 Next we show that the algebraic family $\gfb_n^C$ recovers the hidden symmetries of the hydrogen atom known from physics. We first note that the pointed Lorentzian quadratic space $(\calV,q,w)$ gives rise to the $n$-dimensional Euclidean space $\mathcal{N}=\ker(w)$. The set $\mathcal{N}_0$ of nonzero vectors in $\mathcal{N}$ is the configuration space of the $n$-dimensional hydrogen atom in the usual Euclidean model. We construct a canonical injective morphism of Lie algebras over $\C[t]$ from $\gfb_n^C$ into the centralizer of the Schr\"odinger operator $H$ of the $n$-dimensional hydrogen atom in the algebra of differential operators on $\mathcal{N}_0$, where $t$ acts on the centralizer by multiplication by $H$. For $n=2$ and $n=3$, its image coincides with the algebraic family of hidden symmetries constructed in \cite{MR3827131} and \cite{HIGSON2022108586}, respectively.

The hidden symmetries of the hydrogen atom go back to Pauli, Fock, and Bargmann \cite{Pauli,Fock:1935vv,Bargmann}, and were later placed in a broader dynamical-symmetry framework; see, for example, \cite{Bander1,Bander2,Wulfman,MR2156403,sym12081323}.  The algebraic-family point of view on these hidden symmetries was introduced in \cite{MR3827131,HIGSON2022108586}; it builds on the general formalism of algebraic families of Harish-Chandra pairs and modules developed in \cite{MR4130851,MR4123111}.

The paper is organized as follows.  In Section~\ref{sec:cone-model} we recall the cone model, the realization of the dynamical symmetry algebra by differential operators, and the Schr\"odinger family.  In Section~\ref{sec:cartan-line} we prove the characterization of the Schr\"odinger family.  In Section~\ref{sec4} we construct the Cartan--Schr\"odinger family and describe its real fibers and the associated family of groups.  In Section~\ref{sec:centralizer} we introduce hidden symmetries in general; then, focusing on the standard hidden symmetry $\QNorm_{\mathfrak{s}[t]}(\cfb)$ of $\cfb\subseteq\fs[t]$, we compute the centralizer of the Cartan--Schr\"odinger family and prove the mutual-centralizer theorem.  In Section~\ref{sec:comparison} we relate  $\QNorm_{\mathfrak{s}[t]}(\cfb)$  to the hidden symmetries of the hydrogen atom in the usual Euclidean model.  The appendix contains two technical results on normalizers and centralizers.

\section*{Acknowledgments}
This research was supported by the Israel Science Foundation (grant No. 1040/22).

\section{The cone and its symmetry algebra}\label{sec:cone-model}

In this section we recall the ingredients from \cite{bernstein2026hydrogen} that will be used below: pointed Lorentzian quadratic spaces, the algebra of differential operators on the associated cone, the distinguished orthogonal Lie algebra inside it, the distinguished copy of $\mathfrak{sl}_2$, and the Schr\"odinger family.

\subsection{Pointed Lorentzian quadratic spaces}

A \emph{pointed Lorentzian quadratic space} (PLQS) is a triple $(\calV,q,w)$ such that $(\calV,q)$ is a finite-dimensional real quadratic space of Lorentzian signature and $w\in\calV^*$ has norm $-1$ with respect to the dual quadratic form.  Throughout the paper, except where noted otherwise, we assume that
\[
   \dim_\R\calV=n+1,
   \qquad
   \operatorname{signature}(q)=(n,1),
\]
for some $n\geq 2$.

Let $(V,Q)$ be the complexification of $(\calV,q)$.  We write $B$ for the symmetric bilinear form associated with $Q$ and
\[
   \tau:V\longrightarrow V^*,\qquad \tau(v)=B(v,\cdot),
\]
for the induced isomorphism.

\subsection{Differential operators on the cone}

Let
\[
   C=C_Q=\{v\in V:Q(v)=0\}
\]
be the complex cone and let $\cO_C$ be its coordinate ring.  Since $C$ is affine, the algebra of global algebraic differential operators on $C$ is
\[
   \cD(C)=\bigcup_{k\ge0}\cD^k(C),
\]
where $\cD^k(C)$ consists of the $\C$-linear endomorphisms $D$ of $\cO_C$ such that
\[
   [f_0,[f_1,\ldots,[f_k,D]\ldots]]=0
\]
for all $f_0,\ldots,f_k\in\cO_C$, with $\cO_C$ acting on itself by multiplication.

\subsubsection{The grading}

The natural dilation action of $\C^\times$ gives a homogeneity decomposition
\[
   \cD^k(C)=\bigoplus_{\ell\in\Z}\cD^{k,\ell}(C).
\]
\subsubsection{The generating orthogonal Lie algebra}\label{subsubsec:generating-orthogonal}

The Lie  subalgebra 
\[
   \widetilde\fs
   =\cD^{0,1}(C)\oplus\cD^{1,0}(C)\oplus\cD^{2,-1}(C)
\]
generates $\cD(C)$ as a unital associative algebra.  Its derived Lie algebra
\[
   \fs=[\widetilde\fs,\widetilde\fs]
\]
is called the quantum dynamical symmetry Lie algebra in \cite{bernstein2026hydrogen}.

\begin{theorem*}[Levasseur--Stafford \cite{LevasseurAndStafford2017}]\label{thm:orthogonal-lie-algebra}
The complex Lie algebra $\fs$ is isomorphic to $\mathfrak{so}(n+3,\C)$.  Moreover  $\fs$ generates $\cD(C)$ as a unital complex algebra.
\end{theorem*}

The theorem is a specialization of the relationship between differential operators on quadratic cones and minimal representations of orthogonal Lie algebras; compare \cite[Prop. 3.8 and Cor. 4.4]{LevasseurAndStafford2017} and the earlier work \cite{LevasseurSmithStafford1988}.  Related analytic realizations of minimal representations of orthogonal groups appear in \cite{KO1,KO2,KO3,KobayashiMano2011}.

\subsubsection{The inclusion of \texorpdfstring{$\fs$}{s} in \texorpdfstring{$\cD(V)$}{D(V)}}\label{subsubsec:inclusion-in-DV}

Let $I=(Q)\subset\cO_V$ be the ideal defining $C$.  A differential operator $D\in\cD(V)$ is called \emph{restrictable} if $D(I)\subseteq I$; such an operator acts on $\cO_C=\cO_V/I$.  We denote the algebra of restrictable operators by $\cD(V)_I$.

For $u,v\in V$ define
\[
   L_{u,v}=\tau(u)\partial_v-\tau(v)\partial_u\in\cD(V),
\]
where $\partial_v$ denotes directional differentiation in the direction $v$.  Let
\[
   h=2\sum_{j=1}^{n+1}z_j\frac{\partial}{\partial z_j}+n-1
\]
be the shifted Euler operator. %; equivalently $h=2E+n-1$, where $E$ is the ordinary Euler field on $V$. 
Finally define the linear map
\[
   \psi^Q:V^*\longrightarrow \cD(V)_I,
   \qquad
   \psi^Q(\varphi)=\varphi\,\square_Q-h\,\partial_{\tau^{-1}(\varphi)},
\]
where $\square_Q$ is the constant-coefficient second-order differential operator corresponding to the dual quadratic form.

The restriction map $\cD(V)_I\to\cD(C)$ identifies
\begin{align*}
   \cD^{0,1}(C)&\cong V^*,\\
   \cD^{1,0}(C)&\cong \Span_\C\{1,h,L_{u,v}:u,v\in V\},\\
   \cD^{2,-1}(C)&\cong \psi^Q(V^*).
\end{align*}
Thus
\[
   \widetilde\fs\cong V^*\oplus \Span_\C\{1,h,L_{u,v}:u,v\in V\}\oplus\psi^Q(V^*)
\]
and
\[
   \fs\cong V^*\oplus \Span_\C\{h,L_{u,v}:u,v\in V\}\oplus\psi^Q(V^*).
\]
Under this identification, $\Span\{L_{u,v}\}$ is naturally $\mathfrak{o}(Q)$.
\begin{remark*}
    If $\{e_1,\ldots,e_{n+1}\}$ is a basis for $V$ then 
   $\{\tau(e_1),\ldots,\tau(e_{n+1})\}$ is a basis for $\cD^{0,1}(C)$,   $\{1,h, L_{e_i,e_j}:1\leq i<j\leq n+1\}$ is a basis for $\cD^{1,0}(C)$, and $\{\psi^Q(\tau(e_1)),\ldots,\psi^Q(\tau(e_{n+1}))\}$ is a basis for $\cD^{2,-1}(C)$.
\end{remark*}
\subsubsection{The action of $O(Q)$}\label{subsubsec:OQ-action}

The action of the group $O(Q)$ on $V$ stabilizes the cone $C$, and hence
induces an action on $\mathcal{O}_C$ by $(k\cdot f)(v)=f(k^{-1}v)$ and an
action on $\mathcal{D}(C)$ by conjugation, $k\cdot D=k\, D\, k^{-1}$. The
latter action is by algebra automorphisms and preserves both the order
filtration and the homogeneity grading, since dilations commute with the linear action of
$O(Q)$. Consequently every subspace $\mathcal{D}^{k,\ell}(C)$ is stable, and
so are $\widetilde{\fs}$ and $\fs=[\widetilde{\fs},\widetilde{\fs}]$.
Explicitly, for every $u,v\in V$ and $k\in O(Q)$,
\begin{align}\label{eq:OQ-action}
\begin{split}
    & k\cdot 1=1, \qquad k\cdot h=h, \qquad k\cdot L_{u,v}=L_{ku,kv},\\
    & k\cdot \tau(u)=\tau(ku), \qquad k\cdot\psi^Q(\tau(u))=\psi^Q(\tau(ku)).
\end{split}
\end{align}
In particular, on $\Span\{L_{u,v}:u,v\in V\}\cong\mathfrak{o}(Q)$
the action is the adjoint action. For $k$ in the real group
$O(q)\subseteq O(Q)$, the action commutes with the antiholomorphic involution
$\sigma$ of Section~\ref{subsec:real-sl2}.

\subsubsection{Commutation relations}\label{subsec:commutation}
For $u,v,x,y\in V$ the above-mentioned generators of $\widetilde{\fs}$ satisfy
\begin{align}
   &[L_{u,v},L_{x,y}]
      =B(v,x)L_{u,y}-B(u,x)L_{v,y}+B(u,y)L_{v,x}-B(v,y)L_{u,x},\label{eq:LL}\\
  & [L_{u,v},\tau(x)]
      =B(v,x)\tau(u)-B(u,x)\tau(v),\label{eq:Lt}\\
   &[L_{u,v},\psi^Q(\tau(x))]
      =B(v,x)\psi^Q(\tau(u))-B(u,x)\psi^Q(\tau(v)),\label{eq:Lpsi}\\
   &[\tau(u),\tau(v)]=0,\label{eq:tautau}\\
   &[\psi^Q(\tau(u)),\psi^Q(\tau(v))]=0,\label{eq:psipsi}\\
   &[\psi^Q(\tau(v)),\tau(u)]
       =2L_{v,u}-B(v,u)h,\label{eq:psitau}\\
   &[h,\psi^Q(\tau(v))]=-2\psi^Q(\tau(v)),\label{eq:hpsi}\\
   &[h,\tau(u)]=2\tau(u),\label{eq:htau}\\
   &[h,L_{u,v}]=0.\label{eq:hL}
\end{align}
We shall refer to these formulas collectively as \eqref{eq:LL}--\eqref{eq:hL}; they will be used repeatedly in Section~\ref{sec:centralizer}.  The two zero commutators \eqref{eq:tautau} and \eqref{eq:psipsi} are included because they are needed in the hidden-symmetry and centralizer computations below.

\subsection{The real structure and the distinguished \texorpdfstring{$\mathfrak{sl}_2$}{sl2}}\label{subsec:real-sl2}

\subsubsection{The real structure}\label{231}

The algebra $\cD(C)$ carries a natural antilinear anti-involution $*$, and hence $\widetilde\fs$ carries the antiholomorphic involution
\[
   \sigma(X)=-X^*.
\]
The fixed-point real form, denoted $\widetilde\fs^*(\R)$, is
\[
   \widetilde\fs^*(\R)=i\calV^*\oplus\left( i\R\oplus \Span_\R\{h,L_{u,v}:u,v\in\calV\}\right)\oplus i\psi^Q(\calV^*).
\]

\subsubsection{The distinguished \texorpdfstring{$\mathfrak{sl}_2$ and its Cartan involution}{sl2 and its Cartan involution}}\label{232}

The linear functional $w$ determines an $\mathfrak{sl}_2$-triple in this real form:
\[
   e=iw,
   \qquad
    h,
   \qquad
   f=i\psi^Q(w).
\]
Indeed, since $w$ has norm $-1$, the commutation relations \eqref{eq:psitau}, \eqref{eq:hpsi}, and \eqref{eq:htau}  give
\[
   [h,e]=2e,
   \qquad
   [h,f]=-2f,
   \qquad
   [e,f]=h.
\]
Let
\[
   \fl_w=\Span_\C\{e,h,f\}\cong\mathfrak{sl}_2(\C),
   \qquad
   \fl_w^*(\R)=\Span_\R\{e,h,f\}\cong\mathfrak{sl}_2(\R).
\]
The formulas  
\[
   \theta_w(e)=-f,
   \qquad
   \theta_w(h)=-h,
   \qquad
   \theta_w(f)=-e
\]
define a Cartan involution $\theta_w$ of $\fl_w^*(\R)$.
Its complex-linear extension to $\fl_w$ commutes with $\sigma$. In the introduction, $\fl_w$, $\fl_w^*(\R)$ and $\theta_w$ were denoted by $\fl$, $\fl^{\sigma}$ and $\theta$, respectively.
We will also use these involutions on
\(\C\oplus\fl_w\subset\widetilde\fs\). Since \(1^*=1\), one has
\(\sigma(1)=-1\); we extend \(\theta_w\) by setting
\(\theta_w(1)=1\).

\subsubsection{The Schr\"odinger family}\label{subsec:schrodinger-family}

For $\kappa\in\R$ define
\[
   S_\kappa:\A^1_\C\longrightarrow \C\oplus\fl_w\subset\widetilde\fs,
   \qquad
   S_\kappa(\lambda)=\kappa+\lambda w+\psi^Q(w).
\]
Equivalently,
\[
   S_\kappa(\lambda)=\kappa-i(\lambda e+f).
\]
The image lies in the degree-one filtered piece $\C\oplus\fl_w=\cU(\fl_w)_1$.

\begin{lemma*}\label{lem:functional-equations}
For $\lambda\in\C$ the Schr\"odinger family satisfies
\[
   \sigma(S_\kappa(\lambda))=-S_\kappa(\bar\lambda).
\]
For $\lambda\ne0$ it satisfies
\[
   \theta_w(S_\kappa(\lambda))=\kappa(\lambda+1)-\lambda S_\kappa(\lambda^{-1}),
\]
where $\theta_w$ is extended to $\C\oplus\fl_w$ by fixing the scalar summand.
\end{lemma*}

\begin{proof}
The identities follow immediately from
\[
\begin{gathered}
\sigma(1)=-1,\quad   \sigma(w)=-w,
   \quad
   \sigma(\psi^Q(w))=-\psi^Q(w),\\
    \theta_w(1)=1, \quad \theta_w(w)=-\psi^Q(w),
   \quad
   \theta_w(\psi^Q(w))=-w.
\end{gathered}
\]
\end{proof}

\section{Characterization of the Schr\"odinger family as an algebraic morphism}\label{sec:cartan-line}

In this section, for $\kappa=0$,  we characterize the Schr\"odinger  family   intrinsically in terms of the commuting involutions $(\theta_w,\sigma)$ of $\fl_w$.

\subsection{The standard linear realization}
In this subsection we introduce a natural linear realization of  $\C\oplus\fl_w$.

Let
\[
   L:\C\oplus\fl_w\longrightarrow \mathfrak{gl}_2(\C)
\]
be the  isomorphism of complex Lie algebras determined by
\[
   L(i)=\Id_2,
   \quad
   L(e)=e_{12},
   \quad
   L(f)=e_{21},
   \quad
   L(h)=e_{11}-e_{22}.
\]
Then
\[
   L(S_\kappa(t))=-i\begin{pmatrix}\kappa&t\\ 1&\kappa\end{pmatrix}.
\]
Under $L$, the restrictions to $\fl_w$ of the involution $\sigma$ from Section~\ref{231} and of the involution $\theta_w$ from Section~\ref{232} become
\[
   \sigma_L(X)=\overline X,
   \qquad
   \theta_L(X)=-X^T.
\]

\subsection{Compatible $\mathfrak{sl}_2$-triples}

In this subsection we introduce a notion of compatibility of $\mathfrak{sl}_2$-triples with respect to a pair of involutions which will be used in the characterization of the Schr\"odinger family.

Let $\fg$ be a complex Lie algebra, let $\theta$ be a complex-linear involution of $\fg$, and let $\sigma$ be an antiholomorphic involution of $\fg$ commuting with $\theta$.

\begin{definition*}
An $\mathfrak{sl}_2$-triple $(E,H,F)$ in $\fg$ is called \emph{$(\theta,\sigma)$-compatible} if
\[
   \sigma(E)=E,
   \qquad
   \sigma(H)=H,
   \qquad
   \sigma(F)=F,
   \qquad
   F=-\theta(E).
\]
\end{definition*}

If $(E,H,F)$ is compatible, then $\theta(H)=-H$. Moreover, $\R H$ is a split Cartan subalgebra of  $\Span_{\R}\{E,H,F\}$.

\subsection{Characterization of the Schr\"odinger family for \texorpdfstring{$\kappa=0$}{kappa=0}}\label{subsec:characterization}
Let $(E,H,F)$ be a $(\theta_L,\sigma_L)$-compatible
$\mathfrak{sl}_2$-triple in $\mathfrak{sl}_2(\C)$.

\begin{theorem*}\label{prop:characterization}
Let
\[
   \mathcal S_0:\A^1_\C\longrightarrow\mathfrak{sl}_2(\C)
\]
be a morphism of complex algebraic varieties satisfying:
\begin{enumerate}[label=\textup{(\roman*)}]
   \item
   \[
      \sigma_L(\mathcal S_0(t))
      =-\mathcal S_0(\bar t)
      \qquad\text{for all }t\in\C;
   \]
   \item
   \[
      \theta_L(\mathcal S_0(t))
      =-t\mathcal S_0(t^{-1})
      \qquad\text{for all }t\in\C^\times;
   \]
   \item
   \[
      \mathcal S_0(0)=-iF.
   \]
\end{enumerate}
Then
\[
   \mathcal S_0(t)=-i(tE+F)
   \qquad (t\in\C).
\]
\end{theorem*}

\begin{proof}
Since $\{E,H,F\}$ is a basis of $\mathfrak{sl}_2(\C)$, there are
polynomials $e(t),g(t),f(t)\in\C[t]$ such that
\[
   \mathcal S_0(t)=e(t)E+g(t)H+f(t)F.
\]
Condition \textup{(i)} says that all coefficients of $e$, $g$, and
$f$ are purely imaginary. Condition \textup{(ii)}, using
\[
   \theta_L(E)=-F,\qquad
   \theta_L(H)=-H,\qquad
   \theta_L(F)=-E,
\]
gives
\[
   e(t)F+g(t)H+f(t)E
   =
   te(t^{-1})E+tg(t^{-1})H+tf(t^{-1})F.
\]
Thus
\[
   f(t)=te(t^{-1}),\qquad
   g(t)=tg(t^{-1}),\qquad
   e(t)=tf(t^{-1}).
\]
Since $e$, $g$, and $f$ are polynomials, these identities imply that
they have degree at most one and that
\[
   e(t)=a+bt,\qquad
   f(t)=b+at,\qquad
   g(t)=c(1+t)
\]
for some $a,b,c\in i\R$.

The normalization $\mathcal S_0(0)=-iF$ gives
\[
   a=0,\qquad c=0,\qquad b=-i.
\]
Hence
\[
   \mathcal S_0(t)=-itE-iF=-i(tE+F).
\]
\end{proof}

%%%%

We now explain why the choice of the $(\theta_L,\sigma_L)$-compatible $\mathfrak{sl}_2$-triple in the last theorem is essentially immaterial.

We let $\mathcal{T}$ be the set of all $(\theta_L,\sigma_L)$-compatible $\mathfrak{sl}_2$-triples in $\mathfrak{sl}_2(\C)$. The orthogonal group $O(2)$ acts on $\mathcal{T}$ via conjugation.

\begin{lemma*}\label{lem:compatible-triples}
The action of $O(2)$ on $\mathcal{T}$ is transitive. 
\end{lemma*}

The proof is left to the reader.

\begin{corollary*}\label{cor:schrodinger-characterized}
Up to conjugation by $O(2)$ and the realization $L$, any morphism satisfying the assumptions of Theorem~\ref{prop:characterization} coincides with the Schr\"odinger family $S_0$.  More precisely, there is $R\in O(2)$ such that
\[
   R\mathcal S_0(t)R^{-1}=-ite_{12}-ie_{21}=L(S_0(t))
   \qquad(t\in\C).
\]
\end{corollary*}

\section{The Cartan--Schr\"odinger family of Lie algebras}\label{sec4}
In this section we explain how the Schr\"odinger family gives rise to an algebraic family of complex Lie algebras.

\subsection{Generalities on algebraic families}
Here we recall some basic definitions on the subject of algebraic families of groups and algebras as they appear in \cite{MR4130851,MR4123111}, but adapted to our special case of families over the affine line.
In this case one can replace the sheaf that defines, say, a family of Lie algebras by its global sections.

In this paper an \textit{algebraic family of complex Lie algebras over $\mathbb{A}^1_{\C}$} is a free $\C[t]$-module $\boldsymbol{\mathfrak{g}}$ that is also a Lie algebra over $\C[t]$. 
The fiber of $\boldsymbol{\mathfrak{g}}$ over $\alpha\in \C$ is the complex Lie algebra
\[\boldsymbol{\mathfrak{g}}|_{\alpha}:={\boldsymbol{\mathfrak{g}}} \slash  {(t-\alpha)\C[t]\boldsymbol{\mathfrak{g}}}.\]

Replacing the field $\C$ by $\R$ in the above definitions  one obtains the definition of an \textit{algebraic family of real Lie algebras over $\mathbb{A}^1_{\R}$} and its fibers. Since all the families we consider are over the affine line, we will omit the base variety from the terminology and simply say an algebraic family of complex, respectively real, Lie algebras. 

By restriction of scalars, an algebraic family of complex Lie algebras $\boldsymbol{\mathfrak{g}}$ is also an algebraic family of real Lie algebras that we denote by  $\boldsymbol{\mathfrak{g}}_{\R}$.
An \textit{antiholomorphic involution of an algebraic family of complex Lie algebras $\boldsymbol{\mathfrak{g}}$} is an order-two automorphism $\boldsymbol{\sigma}$ of $\boldsymbol{\mathfrak{g}}_{\R}$ such that 
for every $X\in \boldsymbol{\mathfrak{g}}$ and $\alpha\in \C$, 
\[\boldsymbol{\sigma}(\alpha X)=\overline{\alpha}\boldsymbol{\sigma}( X).\]
The fixed point subspace $\boldsymbol{\mathfrak{g}}^{\boldsymbol{\sigma}}=\{X\in \boldsymbol{\mathfrak{g}}:\boldsymbol{\sigma}(X)=X \}$ is an algebraic family of real Lie algebras over $\mathbb{A}^1_{\R}$.

By definition, an \textit{algebraic family of complex algebraic groups over $\mathbb{A}^1_{\C}$}
is a smooth morphism of complex algebraic varieties 
$\mathbb{G}\longrightarrow \mathbb{A}^1_{\C}$
that carries the structure of 
 a group scheme over $\mathbb{A}^1_{\C}$.

\subsection{The algebraic family generated by \texorpdfstring{$S_{\kappa}$}{S0}}\label{subsec:cartan-schrodinger-family}

In this subsection we define the Cartan--Schr\"odinger family of complex Lie algebras.

\subsubsection{The complex rank-one family}

We define two constant algebraic families of complex Lie algebras over $\mathbb{A}^1_{\C}$:
\[
   \fs[t]=\C[t]\otimes_\C\fs,
   \qquad
   \widetilde\fs[t]=\C[t]\otimes_\C\widetilde\fs
   .
\]
We call $\fs[t]$ the \textit{dynamical symmetry family}, and $\widetilde\fs[t]$ the  \textit{extended dynamical symmetry family}.

Throughout the rest of the paper, for every complex vector space \(W\), we write
\[
W[t]:=\C[t]\otimes_{\C}W.
\]
We identify \(W\) with the subspace of constant sections of \(W[t]\) via
\(v\longmapsto 1\otimes v\). Thus, after this identification, we write \(v\),
rather than \(1\otimes v\), for the corresponding constant section.

We are now ready to make the main definition of this section. 

\begin{definition*}
For $\kappa\in\R$, the \emph{Cartan--Schr\"odinger family} $\cfb(\kappa)$ is the algebraic subfamily  of  $\widetilde\fs[t]$  generated by the section $S_\kappa(t)$:
\[
   \cfb(\kappa)=\C[t]S_\kappa(t).
\]
\end{definition*}

In the standard realization,
\[
   L(\cfb(\kappa))
   =\left\{g(t)\begin{pmatrix}\kappa&t\\1&\kappa\end{pmatrix}:g(t)\in\C[t]\right\}.
\]
When $\kappa=0$ we  will write  $\cfb$ instead of $\cfb(0)$.

\subsubsection{The family \texorpdfstring{$\cfb$}{c} as a centralizer in \texorpdfstring{$\mathfrak{sl}_2(\C[t])$}{sl2}}
In this subsubsection we show that the family $\cfb$ is equal to the centralizer of a matrix in  $\mathfrak{sl}_2(\C[t])$.

Let
\[
   J(t)=\begin{pmatrix}1&0\\0&-t\end{pmatrix}.
\]

\begin{proposition*}\label{prop:rank-one-centralizer}
Inside $\mathfrak{sl}_2(\C[t])$ one has
\[
   L(\cfb)
   =\Cent_{\mathfrak{sl}_2(\C[t])}(L(S_0(t)))
   =\{X\in\mathfrak{sl}_2(\C[t]):X^T J=-JX\}.
\]
\end{proposition*}

\begin{proof}
To determine $\Cent_{\mathfrak{sl}_2(\C[t])}(L(S_0(t)))$ it is enough to find the centralizer of 
\[
   M(t)=iL(S_0(t))=\begin{pmatrix}0&t\\1&0\end{pmatrix}.
\]
Let
\[
   X=\begin{pmatrix}\alpha&\beta\\\gamma&-\alpha\end{pmatrix}
   \in\mathfrak{sl}_2(\C[t]).
\]
The equation $XM=MX$ is equivalent to
\[
   \beta=t\gamma,
   \qquad
   \alpha=0.
\]
This proves the centralizer statement.  The equation $X^TJ=-JX$ gives the same two conditions.
\end{proof}

\subsubsection{The real form and the family of Cartan subalgebras}\label{s423}

We extend $\sigma:\widetilde{\mathfrak{s}}\longrightarrow \widetilde{\mathfrak{s}}$ to an  $\R[t]$-linear  antiholomorphic involution $\boldsymbol{\sigma}$ of $\widetilde\fs[t]$. 
\begin{lemma*}
   The family $\cfb$ is stable under $\boldsymbol{\sigma}$, and the corresponding family of real Lie algebras $\cfb^{\boldsymbol{\sigma}}$ is generated by $iS_0(t)$.  
   For real $t\neq0$, the fiber $\cfb^{\boldsymbol{\sigma}}|_t$  inside $\fl_w^*(\R)\cong\mathfrak{sl}_2(\R)$ is a Cartan subalgebra:

  \[
   \R\,iS_0(t)\subset\mathfrak{sl}_2(\R)\quad\text{is}\quad
   \begin{cases}
      \text{split}\ (\cong\mathfrak{so}(1,1)),&t>0,\\
      \text{compact}\ (\cong\mathfrak{so}(2)),&t<0,
   \end{cases}
   \]
   while for $t=0$ it is the nilpotent line spanned by $i\psi^Q(w)$.
\end{lemma*}
\begin{proof}
Since for $t\in \R$
\[
   \sigma(S_0(t))=-S_0(t),
\]
the family $\cfb$ is stable under $\boldsymbol{\sigma}$, and the corresponding family of  real Lie algebras $\cfb^{\boldsymbol{\sigma}}$ is generated by $iS_0(t)$.  In matrix form,
\[
   L(\cfb^{\boldsymbol{\sigma}})|_t
   =\left\{\begin{pmatrix}0&t\gamma\\\gamma&0\end{pmatrix}:\gamma\in\R\right\}.
\]
%%%
The generator $\begin{pmatrix}0&t\\1&0\end{pmatrix}$ has eigenvalues $\pm\sqrt{t}$, which are real and nonzero for $t>0$, purely imaginary and nonzero for $t<0$, and zero for $t=0$.  Hence $\R\,iS_0(t)$ is a split Cartan subalgebra of $\mathfrak{sl}_2(\R)$ for $t>0$, a compact Cartan subalgebra for $t<0$, and the nilpotent line for $t=0$.
\end{proof}

\subsubsection{The associated family of groups}\label{s424}

\begin{proposition*}
    The family $L(\cfb)$ is the Lie algebra of the algebraic family of complex algebraic groups
    \begin{align*}
    \Gfb
    &=\left\{(t,g)\in \mathbb{A}^1_{\C}\times SL_2(\C)\,\middle|\,g^TJ(t)g=J(t) \right\}  \\
    &=\left\{\left(t,\begin{pmatrix}\alpha&t\gamma\\\gamma&\alpha\end{pmatrix}\right)\in\A^1_\C\times SL_2(\C)\,\middle|\,  \alpha^2-t\gamma^2=1 \right\}.
    \end{align*}
Its  fibers satisfy 
\[
   \Gfb|_t\cong
   \begin{cases}
      SO(2,\C),&t\ne0,\\
     \mu_2\times\mathbb{G}_a,&t=0.
   \end{cases}
\]
\end{proposition*}
The proof follows from standard calculations and Proposition~\ref{prop:rank-one-centralizer}.

\begin{remark*}
The family $\Gfb$ is isomorphic to the canonical family attached in \cite{Bar2017} to the rank-one orthogonal group with its commuting involutions, but here it is realized inside the constant family with fiber $SL_2(\C)$.
\end{remark*}

\section{Hidden symmetries of the Schr\"odinger family in $\mathcal{D}(C)$}\label{sec:centralizer}
In this section we   define a notion of hidden symmetry attached to a subalgebra of a Lie algebra.  
We explicitly describe the standard hidden symmetry $\QNorm_{\mathfrak{s}[t]}(\cfb)$ of the Cartan--Schr\"odinger family $\cfb$. We also show that $\QNorm_{\mathfrak{s}[t]}(\cfb)$ gives rise to a pair of mutually centralizing families in $\fs[t]$.
 
\subsection{Hidden symmetries of a Lie subalgebra}
In this subsection we define and discuss hidden symmetries associated with embeddings of Lie
algebras.  
\subsubsection{A hidden symmetry over a field}
Let $\fg$ be a complex Lie algebra and let
$\mathfrak m$  be  a Lie subalgebra of $\fg$.  We define the functor of $\mathfrak m$-solutions   
\[\operatorname{Sol}_{\mathfrak m}:\boldsymbol{M}(\fg)\longrightarrow  \operatorname{Vec}_{\mathbb{C}}\]
from the category of  $\fg$-modules   to the category of complex vector spaces.  
For a $\fg$-module $X$, 
the solution space of $\mathfrak m$ in $X$ is given  by
\[
   \operatorname{Sol}_{\mathfrak m}(X)
   :=\{x\in X:\mathfrak m\cdot x=0\}.
\]

We regard $\mathfrak m$, through its action on $X$, as a system of equations
and $\operatorname{Sol}_{\mathfrak m}(X)$ as its space of solutions.
Recall that $\operatorname{End}(\operatorname{Sol}_{\mathfrak m})$ is the  algebra of endomorphisms of the functor $\operatorname{Sol}_{\mathfrak m}$. An element of $\operatorname{End}(\operatorname{Sol}_{\mathfrak m})$ is a collection \[\{T_X\in\operatorname{End}_{\C}(\operatorname{Sol}_{\mathfrak m}(X)) : X \in \boldsymbol{M}(\fg) \},\]
such that for
every morphism of $\fg$-modules $F:X\longrightarrow Y$, 
\[
    \operatorname{Sol}_{\mathfrak m}(F)T_X= T_Y\operatorname{Sol}_{\mathfrak m}(F).
\]

\begin{definition*}
A \emph{hidden symmetry} for $\mathfrak m\subset\fg$  is an action of a Lie algebra $\mathfrak{h}$ on the functor $\operatorname{Sol}_{\mathfrak m}$. Equivalently, it is a morphism of complex  Lie algebras 
\[\rho:\mathfrak h\longrightarrow \operatorname{End}(\operatorname{Sol}_{\mathfrak m}).\]
\end{definition*}

\begin{example*}[The obvious hidden symmetries]
The Lie algebra morphisms
\[\mathbb{I}:\operatorname{End}(\operatorname{Sol}_{\mathfrak m})\longrightarrow \operatorname{End}(\operatorname{Sol}_{\mathfrak m}),\qquad   \{0\}\longrightarrow \operatorname{End}(\operatorname{Sol}_{\mathfrak m}),\]
where the first is the identity map and the second the zero map, are obvious hidden symmetries.
\end{example*}
We denote the normalizer of $\mathfrak m$ in $\fg$ by
\[
   \Norm_{\fg}(\mathfrak m)=\Norm(\mathfrak m)
   :=\{x\in\fg:[x,\mathfrak m]\subseteq\mathfrak m\},
\]
and define a quotient Lie algebra by    \[\QNorm_{\fg}({\mathfrak m})=\QNorm({\mathfrak m}):= \Norm_{\fg}(\mathfrak m)/\mathfrak m.\]

Both $\Norm_{\fg}(\mathfrak m)$ and $\QNorm_{\fg}({\mathfrak m})$  
are hidden symmetries for $\mathfrak m\subset\fg$.
We call $\QNorm_{\fg}({\mathfrak m})$ the \emph{standard hidden symmetry} and we denote the corresponding representation  by 
\[\widetilde{\rho}:\QNorm_{\fg}({\mathfrak m})\longrightarrow \operatorname{End}(\operatorname{Sol}_{\mathfrak m}).\]

\subsubsection{A hidden symmetry  over a ring}\label{n541}
The definition of a hidden symmetry from the previous subsubsection  also makes sense when we replace the complex field by any commutative ring with unit.

Fix  a commutative ring  $R$. Let $\fg$ be a Lie algebra over $R$,  
$\mathfrak m$ a Lie subalgebra of $\fg$ which is in particular also an $R$-submodule of $\fg$.  We denote the category of  $R$-modules that are equipped with an action of $\fg$ via endomorphisms of $R$-modules by $\boldsymbol{M}(\fg,R)$. We denote the category of $R$-modules by $\boldsymbol{M}(R)$.
These two categories are the domain and codomain for the solution functor:
\[\operatorname{Sol}_{\mathfrak m}:\boldsymbol{M}(\fg,R)\longrightarrow  \boldsymbol{M}(R).\]

In this case $\operatorname{End}(\operatorname{Sol}_{\mathfrak m})$ is a Lie algebra over $R$.  

A hidden symmetry in this setting is a Lie algebra
$\mathfrak h$ over $R$ together with an $R$-linear morphism of Lie algebras
\[
   \mathfrak h\longrightarrow
   \operatorname{End}(\operatorname{Sol}_{\mathfrak m}),
\]
where the target consists of  endomorphisms of the functor $\operatorname{Sol}_{\mathfrak m}$ whose
components are $R$-linear, with the commutator bracket.

\subsubsection{An associative algebra version of  hidden symmetry}\label{N513} 

There is also a natural associative algebra  generalization  of this construction. 
Given an $R$-algebra $A$ and a left ideal $I$ of $A$, we have a solution functor 
\[\operatorname{Sol}_I:\boldsymbol{M}(A)\longrightarrow  \boldsymbol{M}(R)\]
from the category of left $A$-modules to $\boldsymbol{M}(R)$.
The normalizer of $I$ is 
\[
   \Norm_{A}(I)=\Norm(I):=\{a\in A:Ia\subseteq I\}
\]
and the  normalizer
quotient is 
\[
   \QNorm_{A}(I)=\QNorm(I):=\Norm_{A}(I)/I.
\]
Both $\Norm_{A}(I)$ and $\QNorm_{A}(I)$ act on the functor $\operatorname{Sol}_{I}$,  and in this sense form a hidden symmetry for $I$.

This is closely related to Mickelsson, or reduction, algebras, whose
normalizer quotients act on spaces of invariant or singular vectors
\cite{Mickelsson1973,KhoroshkinOgievetsky2008}.  A closely related
construction occurs in the theory of higher symmetries of differential
operators.  There one considers differential operators that preserve the
solution space of a given differential equation, modulo operators that act
trivially on that solution space
\cite{Eastwood2005,LevasseurAndStafford2017}.  Our
construction is the corresponding Lie-algebraic notion attached directly
to an embedding $\mathfrak m\subseteq\fg$.

\subsection{Explicit description of the standard hidden symmetry  $\QNorm_{\mathfrak{s}[t]}(\cfb)$}\label{s51} 
In this subsection we consider the standard hidden symmetry 
\[
   \widetilde{\rho}:\QNorm_{\mathfrak{s}[t]}(\cfb) \longrightarrow \operatorname{End}(\operatorname{Sol}_{\cfb})
\]
of the Cartan--Schr\"odinger family $\cfb$.
We realize  $\QNorm_{\mathfrak{s}[t]}(\cfb)$ as a canonical subfamily  of the centralizer $  \Cent_{\fs[t]}(\cfb)$ of $\cfb$ in $\fs[t]$.

As in previous sections we assume that $(\calV,q,w)$ is an $(n+1)$-dimensional pointed Lorentzian quadratic space. 
Recall from Subsubsection~\ref{subsubsec:OQ-action} that $O(Q)$ acts on
$\mathcal{D}(C)$ and that $\widetilde{\fs}$ and $\fs$ are stable under this
action. Let
\[
   K:=\Stab_{O(Q)}(w)
\]
be the stabilizer of $w$ with respect to the dual action of $O(Q)$ on $V^*$.  We extend the action of $O(Q)$ from $\fs$ and $\widetilde{\fs}$ to the constant families of complex Lie algebras
$\widetilde\fs[t]$ and
$\fs[t]$ by $\C[t]$-linearity.

\begin{theorem*}
  \begin{enumerate}
      \item The normalizer  $\Norm_{\fs[t]}(\cfb)$ is equal to the centralizer $\Cent_{\fs[t]}(\cfb)$.
      \item The centralizer $\Cent_{\fs[t]}(\cfb)$ is a $K$-stable algebraic family of complex Lie algebras. 
      \item The subspace of $K$-invariants in the centralizer $\Cent_{\fs[t]}(\cfb)$ is equal to $\cfb$.
      \item The unique $K$-stable complement of $\cfb$ in $\Cent_{\fs[t]}(\cfb)$, which we denote by $\gfb_n^C$, is an algebraic family of complex Lie algebras.
      \item The composite of the inclusion and the natural projection
\[
   \gfb_n^C\lhook\joinrel\longrightarrow
   \Cent_{\fs[t]}(\cfb)\longrightarrow
   \Cent_{\fs[t]}(\cfb)/\cfb
   =\QNorm_{\mathfrak{s}[t]}(\cfb)
\]
is an isomorphism of algebraic families of complex Lie algebras.
\end{enumerate}  
\end{theorem*}
We note that item \textit{5} in the last theorem   allows us to identify $\gfb_n^C$ with the standard hidden symmetry of $\cfb\subset \fs[t]$ via 
\[ \gfb_n^C\cong \QNorm_{\mathfrak{s}[t]}(\cfb)   \xlongrightarrow{\widetilde{\rho}}\operatorname{End}(\operatorname{Sol}_{\cfb}).
\]

Before proving the theorem we shall make 
an interlude on the isotypic decomposition of representations of complex reductive groups on free 
$\C[t]$-modules and determine the $K$-isotypic decomposition of $\Cent_{\fs[t]}(\cfb)$.

 \subsubsection{The $K$-isotypic decomposition of $\Cent_{\fs[t]}(\cfb)$}\label{s542}
 In this subsubsection we study the $K$-isotypic decomposition of $\Cent_{\fs[t]}(\cfb)$. In this scenario our complex reductive algebraic group $K$ acts algebraically on the free $\C[t]$-module $\Cent_{\fs[t]}(\cfb)$, via automorphisms of $\C[t]$-modules. This forces the $K$-isotypic components to be $K$-stable free $\C[t]$-modules.

Let $e_{n+1}\in\calV$ be the  vector determined by
\[
   w(e_{n+1})=1,
   \qquad q(e_{n+1})=-1.
\]
Equivalently, $\tau(e_{n+1})=-w$.  Put
\[\mathcal{N}=\mathcal{N}_w:=\ker(w)\subset \mathcal{V},\quad N=N_w:=\Span_{\C}\{\mathcal{N}_w\}\subset V.\]
It is well known that the algebraic representation of $K\cong O(n,\C)$ on the complex vector space $N$ is irreducible. 
Later on we shall use the facts that the representation $\bigwedge\nolimits^2 N$ is also irreducible and not isomorphic to $N$, and that both representations have no nonzero $K$-fixed vectors.
For $u\in N$ we define
\[
   R_u=\frac{i}{2}\bigl(\psi^Q(\tau(u))-t\tau(u)\bigr),
\]
and 
\[
   \kfb_n^C=\Span_{\C[t]}\{L_{u,v}:u,v\in N\},
   \qquad
   \pfb_n^C=\Span_{\C[t]}\{R_u:u\in N\}.
\]
Clearly $\kfb_n^C$ centralizes $S_0(t)$ in $\fs[t]$.
A direct calculation shows that $\pfb_n^C$ does so as well.

\begin{remark*}
  The representation $N$ of $K$ is usually called the standard  or the defining representation of $K$. The representation $\bigwedge\nolimits^2 N$ is isomorphic to the adjoint representation of $K$ on its Lie algebra. 
\end{remark*}

\begin{proposition*}
   The decomposition $\Cent_{\fs[t]}(\cfb)=\cfb\oplus \kfb_n^C\oplus\pfb_n^C$ is the $K$-isotypic decomposition of $\Cent_{\fs[t]}(\cfb)$ with    
   $\Cent_{\fs[t]}(\cfb)^K=\cfb$, $\kfb_n^C\cong \bigl(\bigwedge\nolimits^2 N\bigr)[t]$ and
$\pfb_n^C\cong N[t]$.
\end{proposition*}

\begin{proof}
Since \(\cfb\) is spanned by
\[
S_0(t)
=-\bigl(t\tau(e_{n+1})+\psi^Q(\tau(e_{n+1}))\bigr),
\]
an element \(X\in\fs[t]\) lies in
\(\Cent_{\fs[t]}(\cfb)\) if and only if it commutes with
\(t\tau(e_{n+1})+\psi^Q(\tau(e_{n+1}))\).

Choose an orthonormal basis
\(\{e_1,\ldots,e_n\}\) of \(\mathcal{N}\). Together with \(e_{n+1}\),
these vectors determine the basis of \(\fs[t]\) described in the remark
in Subsubsection~\ref{subsubsec:inclusion-in-DV}. Writing \(X\) in
that basis and comparing coefficients, the commutation relations
\eqref{eq:LL}--\eqref{eq:hL} show that \(X\) commutes with
\(t\tau(e_{n+1})+\psi^Q(\tau(e_{n+1}))\) if and only if it has the
unique form
\[
\begin{aligned}
X={}&c_{n+1}
 \bigl(t\tau(e_{n+1})+\psi^Q(\tau(e_{n+1}))\bigr)\\
&+\sum_{i=1}^{n}c_i
 \bigl(\psi^Q(\tau(e_i))-t\tau(e_i)\bigr)
 +\sum_{1\le i<j\le n}d_{ij}L_{e_i,e_j},
\end{aligned}
\]
where \(c_{n+1},c_i,d_{ij}\in\C[t]\). Since
\[
\psi^Q(\tau(e_i))-t\tau(e_i)=-2iR_{e_i},
\]
this gives
\[
\Cent_{\fs[t]}(\cfb)
=\cfb\oplus\pfb_n^C\oplus\kfb_n^C.
\]

The first summand is the \(K\)-fixed isotypic component of the centralizer. 

Clearly the two maps
\begin{align}
F_1:N[t]
&\longrightarrow
\pfb_n^C=\Span_{\C[t]}\{R_u:u\in N\},
\label{eq:T1}\\
f(t)u&\longmapsto f(t)R_u
\nonumber
\end{align}
and
\begin{align}
F_2:\bigl(\bigwedge\nolimits^2 N\bigr)[t]
&\longrightarrow
\kfb_n^C=\Span_{\C[t]}\{L_{u,v}:u,v\in N\},
\label{eq:T3}\\
f(t)(u\wedge v)&\longmapsto f(t)L_{u,v}
\nonumber
\end{align}
are isomorphisms of algebraic representations of $K$ on free $\C[t]$-modules.
This, together with the above-mentioned facts on the representations $N$ and $\bigwedge\nolimits^2 N$, implies the proposition.
\end{proof}

\subsubsection{Proof of the theorem}
For the reader's convenience, we restate Theorem~\ref{s51}. 

\begin{theorem*}
  \begin{enumerate}
      \item The normalizer  $\Norm_{\fs[t]}(\cfb)$ is equal to the centralizer $\Cent_{\fs[t]}(\cfb)$.
      \item The centralizer $\Cent_{\fs[t]}(\cfb)$ is a $K$-stable algebraic family of complex Lie algebras. 
      \item The subspace of $K$-invariants in the centralizer $\Cent_{\fs[t]}(\cfb)$ is equal to $\cfb$.
      \item The unique $K$-stable complement of $\cfb$ in $\Cent_{\fs[t]}(\cfb)$, which we denote by $\gfb_n^C$, is an algebraic family of complex Lie algebras.
      \item The composite of the inclusion and the natural projection
\[
   \gfb_n^C\lhook\joinrel\longrightarrow
   \Cent_{\fs[t]}(\cfb)\longrightarrow
   \Cent_{\fs[t]}(\cfb)/\cfb
   =\QNorm_{\mathfrak{s}[t]}(\cfb)
\]
is an isomorphism of algebraic families of complex Lie algebras.
\end{enumerate}  
\end{theorem*}

\begin{proof}%[Proof of the theorem in Subsection~\ref{s51}]
We use the following lemma, which is proved in Appendix~\ref{appen1}.

\begin{lemma*}
Let $\fg$ be a Lie algebra over a commutative ring $R$ that is equipped with a $\fg$-invariant symmetric $R$-bilinear form $\beta:\fg\times \fg \longrightarrow R$. Let $X\in \fg$ be an element such that $\beta(X,X)\in R$ is not a zero-divisor. Then
\[\Norm_{\fg}(RX)={\Cent}_{\fg}(RX).\]
\end{lemma*}

Applying the lemma to $\fg=\fs[t]$, $R=\C[t]$, $\beta$ taken to be the Killing form, and $X=S_0(t)$, for which $\beta(S_0(t),S_0(t))=-2t\,\beta(e,f)$ is a nonzero element of $\C[t]$, gives $\Norm_{\fs[t]}(\cfb)=\Cent_{\fs[t]}(\cfb)$, which is item \textit{1} of the theorem.

By \eqref{eq:OQ-action}, $K$ fixes the family
\[
\cfb=\C[t](\psi^Q(w)+tw).
\]
Hence $\Cent_{\fs[t]}(\cfb)$ is $K$-stable. It is a $\C[t]$-Lie subalgebra of $\fs[t]$, and it is free
because it is a submodule of a free module over the PID $\C[t]$.
This proves
item \textit{2}.

Item \textit{3}, namely $\Cent_{\fs[t]}(\cfb)^K=\cfb$, was proved in the proposition in Subsubsection~\ref{s542}. By the same
proposition, the unique $K$-stable complement of $\cfb$ in
$\Cent_{\fs[t]}(\cfb)$ is
$\gfb_n^C=\kfb_n^C\oplus\pfb_n^C$.

The commutation relations \eqref{eq:LL}--\eqref{eq:hL} imply that
\[
[\kfb_n^C,\kfb_n^C]\subseteq\kfb_n^C,\qquad
[\kfb_n^C,\pfb_n^C]\subseteq\pfb_n^C,\qquad
[\pfb_n^C,\pfb_n^C]\subseteq\kfb_n^C.
\]
Hence $\gfb_n^C$ is closed under the Lie bracket, proving item
\textit{4}.
Item \textit{5} follows immediately from items~\textit{1} and~\textit{4}.
\end{proof}

 \begin{remark*}
By a direct calculation, for every $\alpha\neq 0$,
the   normalizer $\Norm_{\fs}\bigl(\cfb|_{t=\alpha}\bigr)$ of the fiber $\cfb|_{t=\alpha}$ of the Cartan--Schr\"odinger family over $\alpha$ is
isomorphic to $\bigl(\Norm_{\fs[t]}(\cfb)\bigr)|_{t=\alpha}$, the fiber over $\alpha$ of the normalizer family
$\Norm_{\fs[t]}(\cfb)$.
For $\alpha=0$ the situation is different: 
\[
   \Norm_{\fs}\bigl(\cfb|_{t=0}\bigr)
   =\bigl(\cfb\oplus\gfb_n^C\bigr)|_{t=0}\rtimes\C h= \bigl(\Norm_{\fs[t]}(\cfb)\bigr)|_{t=0}\rtimes \C h.
\] 
In particular, the collection  $\left\{\bigl(\Norm_{\fs[t]}(\cfb)\bigr)|_{t=\alpha}:\alpha\in \C\right\}$ consists of  fibers of a well-behaved flat family, in fact a free module over $\C[t]$, while the dimension of the constituents of  the collection $\left\{\Norm_{\fs}\bigl(\cfb|_{t=\alpha}\bigr):\alpha\in \C\right\}$  jumps at zero.  This illustrates that taking normalizers need not commute
with specialization, and highlights an advantage of working
with algebraic families.
\end{remark*}

\subsubsection{Concrete  basis for $\gfb_n^C$}\label{s512}
We keep the above notation and in particular  $\{e_1,\ldots,e_n\}$ stands for a fixed orthonormal basis for $\mathcal{N}$.
For $ 1\leq i,j \leq n$ we define $L_{ij}=L_{e_i,e_j}$  and $R_i=R_{e_i}$.

\begin{lemma*}
  The set
\[
   B^C:=\{L_{ij}:1\le i<j\le n\}\cup\{R_i:1\le i\le n\}
\]
is a $\C[t]$-basis of $\gfb_n^C$.  In addition the corresponding structure constants of $\gfb_n^C$ are given by 
\begin{align}
   [L_{ij},L_{kl}]
      &=\delta_{jk}L_{il}-\delta_{ik}L_{jl}-\delta_{jl}L_{ik}+\delta_{il}L_{jk},\label{eq:coneLL}\\
   [L_{ij},R_k]
      &=\delta_{jk}R_i-\delta_{ik}R_j,\label{eq:coneLR}\\
   [R_i,R_j]
      &=tL_{ij}.\label{eq:coneRR}
\end{align}
\end{lemma*}

\begin{proof}
Since $F_1$ and $F_2$ are isomorphisms of free $\C[t]$-modules, and since
\[
\{e_i:1\le i\le n\}
\quad\text{and}\quad
\{e_i\wedge e_j:1\le i<j\le n\}
\]
are $\C[t]$-bases of $N[t]$ and
$\bigl(\bigwedge\nolimits^2N\bigr)[t]$, respectively, the set $B^C$
is a basis of $\gfb_n^C$.
    The commutation relations can be verified using  equations  \eqref{eq:LL}--\eqref{eq:hL}.
\end{proof}

\subsection{The mutual-centralizer pair in $\fs[t]$}\label{subsec:centralizer-theorem}

\begin{theorem*}\label{thm:centralizer}
Fix a natural number $n$ greater than or equal to $2$.  The pair of subfamilies  $(\cfb,\cfb\oplus\gfb_n^C)$ is a pair of mutually centralizing families in $\fs[t]$.
\end{theorem*}

\begin{proof}
By the proposition in Subsubsection~\ref{s542} and item \textit{4} of Theorem~\ref{s51}, 
\[
   \Cent_{\fs[t]}(\cfb)=\cfb\oplus\gfb_n^C.
\]
We now show that 
\[
   \Cent_{\fs[t]}(\cfb\oplus\gfb_n^C)=\cfb.
\]
We note that 
\[
   \Cent_{\fs[t]}(\cfb\oplus\gfb_n^C)
   =\Cent_{\fs[t]}(\cfb)\cap \Cent_{\fs[t]}(\gfb_n^C)
   =\bigl(\cfb\oplus\gfb_n^C\bigr)\cap \Cent_{\fs[t]}(\gfb_n^C).
\]
For $x=a+z$ with $a\in\cfb$ and $z\in\gfb_n^C$, the condition
$[x,\gfb_n^C]=0$ is equivalent to $[z,\gfb_n^C]=0$, i.e., to $z$ lying in
the center of $\gfb_n^C$. It therefore suffices to show that the center of
the $\C[t]$-Lie algebra $\gfb_n^C$ is trivial.  Let $z\in \gfb_n^C$. Since $B^C$ is a basis of $\gfb_n^C$  (see Lemma~\ref{s512}),  there exist unique  $a_{ij},b_k\in\C[t]$ such that 
\[
   z=\sum_{1\le i<j\le n}a_{ij}L_{ij}+\sum_{k=1}^{n}b_kR_k.
\]
Assume further that $z$ belongs to the center of $\gfb_n^C$. Fix $l\in\{1,\ldots,n\}$. By \eqref{eq:coneLR} and
\eqref{eq:coneRR},
\[
   0=[z,R_l]
   =\sum_{1\le i<j\le n}a_{ij}\bigl(\delta_{jl}R_i-\delta_{il}R_j\bigr)
   +\sum_{k\ne l}b_k\,tL_{kl}.
\]
Since $B^C$ is a basis and $\C[t]$ is a domain, the coefficient of $L_{kl}$
gives $b_k=0$ for every $k\ne l$, and letting $l$ vary (using $n\ge2$) gives
$b_k=0$ for all $k$; the coefficients of the $R_i$ give $a_{il}=0$ for $i<l$
and $a_{lj}=0$ for $l<j$, and letting $l$ vary gives $a_{ij}=0$ for all
$i<j$. Hence $z=0$, and the center of $\gfb_n^C$ must be trivial. 
\end{proof}

\begin{remark*}\label{rem:centralizer-family-not-fiber}
The pair of subfamilies
$(\cfb,\cfb\oplus\gfb_n^C)$ of $\fs[t]$ is an example of a family version of the notion  of dual pairs  \cite{Howe1989}. In fact, for $\alpha\neq 0$ the fiber  $(\cfb|_{\alpha},\cfb|_{\alpha}\oplus\gfb_n^C|_{\alpha})$ is a reductive dual pair in  $\fs[t]|_{\alpha}\simeq \fs$. For $\alpha=0$, the pair $(\cfb|_{0},\cfb|_{0}\oplus\gfb_n^C|_{0})$ is a (non-reductive) dual pair in  $\fs[t]|_{0}\simeq \fs$.
\end{remark*}

\subsection{The real form of $ \Cent_{\fs[t]}(\cfb)$ }
\subsubsection{The real form of $\gfb_n^C$}\label{s541}
Recall the antiholomorphic involution $\boldsymbol{\sigma}:\fs[t]\longrightarrow \fs[t]$ from Subsubsection~\ref{s423}.

As shown in Lemma~\ref{s423}, the family
\(\cfb\) is stable under \(\boldsymbol\sigma\) and satisfies
\[
   (\cfb)^{\boldsymbol\sigma}|_t\cong
   \begin{cases}
      \mathfrak{so}(1,1),&t>0,\\
      \R,&t=0,\\
      \mathfrak{so}(2),&t<0.
   \end{cases}
\]
In this subsubsection we prove a similar statement for $\gfb_n^C$.

\begin{proposition*}\label{prop:cone-real-form}
The family \(\gfb_n^C\) is stable under the antiholomorphic involution \(\boldsymbol\sigma\) induced from \(\sigma\).  Its fixed-point family is the \(\R[t]\)-module generated by the same basis \(B^C\), and its real fibers satisfy
\[
   (\gfb_n^C)^{\boldsymbol\sigma}|_t\cong
   \begin{cases}
      \mathfrak{so}(n,1),&t>0,\\
      \mathfrak{so}(n)\ltimes\R^n,&t=0,\\
      \mathfrak{so}(n+1),&t<0.
   \end{cases}
\]
\end{proposition*}

\begin{proof}
For \(u,v\in \mathcal{N}\), the involution fixes \(L_{u,v}\) and \(R_u\).  Hence the fixed-point family is generated over \(\R[t]\) by the elements \(L_{ij}\) and \(R_i\).  The fiber identifications follow directly from the brackets \eqref{eq:coneLL}--\eqref{eq:coneRR}: after rescaling the \(R_i\)'s by \(|t|^{-1/2}\) for \(t\ne0\), the sign of \(t\) distinguishes the noncompact and compact orthogonal real forms, while at \(t=0\) the span of the \(R_i\)'s is an abelian ideal transforming under the standard representation of \(\mathfrak{so}(n)\).
\end{proof}
\begin{remark*}
The proposition above and
Lemma~\ref{s423} show that, as the real parameter
\(t\) passes from negative values through zero to positive values, the
real hidden-symmetry fibers pass from
\[
\mathfrak{so}(n+1)
\quad\text{through}\quad
\mathfrak{so}(n)\ltimes\R^n
\quad\text{to}\quad
\mathfrak{so}(n,1),
\]
while simultaneously the real Cartan--Schr\"odinger fibers  (which encode   the Schr\"odinger equation with $\kappa=0$) pass from
\[
\mathfrak{so}(2)
\quad\text{through}\quad
\R
\quad\text{to}\quad
\mathfrak{so}(1,1).
\]
Since \(t\) corresponds to the eigenvalue of the Schr\"odinger operator (see Section~\ref{sec:comparison}), it has the physical
interpretation of energy.
\end{remark*}

\section{From hidden symmetries in 
 the cone model to those  in  the usual physical model  }\label{sec:comparison}
In this section  
we explain the connection between the recently introduced  model for the $n$-dimensional hydrogen atom system on the cone $C$  and the standard physical model on an $n$-dimensional Euclidean space. 
This allows us to  identify solutions of the Schr\"odinger family $S_\kappa(t)$  in a completion $\mathcal{S}c_+^{\dagger}$ of the Schwartz space $\mathcal{S}c_+$ of $C_+(\R)$ (see \cite{bernstein2026hydrogen}) with physical solutions of the Schr\"odinger equation on the standard physical  Euclidean model.

Throughout this section, as in Section~\ref{sec:centralizer},
we assume that $(\calV,q,w)$ is an $(n+1)$-dimensional
pointed Lorentzian quadratic space with $n\geq2$.

 \subsection{From the cone to the Euclidean space }
Recall the subspace  $\mathcal{N}= \ker(w)\subset \mathcal{V}$. It is  an  $n$-dimensional   Euclidean space.  We let 
$\mathcal{N}_0$ stand for the smooth manifold $\mathcal{N}\setminus\{0\}$.  We denote  by $\mathcal{D}(\mathcal{N}_{0})$ the complex algebra of differential operators  with smooth coefficients on  $\mathcal{N}_0$.

In physics, for any fixed $\kappa\geq 0$,  \textit{the Schr\"odinger operator of the $n$-dimensional hydrogen atom system} attached to  the Euclidean space $\mathcal{N}$ is the differential operator   
\[
   H=H_{\kappa}^n:=-\Delta-\frac{\kappa}{r}\in \mathcal{D}(\mathcal{N}_{0}),
\]
where $\Delta$ is the Laplacian of $\mathcal{N}$. 
We introduce 
 the \textit{characteristic Schr\"odinger family} as 
\[
H(t):=H-t \in \mathcal{D}(\mathcal{N}_{0})[t].
\]

We now relate the above to the cone model. Recall that the upper half  real cone is given by
\[
   C_{+}(\R)=\{v\in C(\R):\ w(v)>0\}.
\]

Restriction of  the orthogonal projection $\mathcal{V}\longrightarrow \mathcal{N}$
 to $C_{+}(\R)$ is  a diffeomorphism $\pi:C_{+}(\R)\longrightarrow \mathcal{N}_{0}$ of smooth manifolds.

The diffeomorphism $\pi$ induces a morphism of complex algebras from $\cD(C)$ into $\cD(\mathcal{N}_{0})$. 
Since $C_+(\R)$ is Zariski dense in $C$, this morphism  is injective.
By scalar extension we obtain an %$K(\R)$-equivariant  
injective morphism of $\C[t]$-algebras
\[
\widetilde{\pi}:
\cD(C)[t]\longrightarrow\cD(\mathcal{N}_{0})[t].
\]
By direct calculations,
\[
   \widetilde\pi(S_\kappa(t))
   =\kappa+tr+r\Delta
   =-r(H-t)=-rH(t).
\]
Since $r$ is nowhere zero on $\mathcal{N}_0$, for every $\lambda\in\C$ a smooth
function $f$ on $\mathcal{N}_0$ satisfies $(H-\lambda)f=0$ if and only if
$\pi^*f$ satisfies $S_\kappa(\lambda)\pi^*f=0$ on
$C_+(\R)$.

\subsection{Hidden symmetries of   $H-t$ in the  Euclidean space }\label{subsec:canonical-mu}
In this subsection we consider the   associative algebra version of hidden symmetry for the $n$-dimensional hydrogen atom system. We consider one such associative algebra   hidden symmetry  in $\mathcal{D}(C)[t]$ and we map it to another such in $\cD(\mathcal{N}_{0})[t]$.   At the end of this subsection  we realize the hidden symmetry Lie algebra $\gfb^C_n$ from Theorem~\ref{s51} inside $\Cent_{\cD(\mathcal{N}_{0})}(H)$ and relate it to classical hidden symmetries.

\subsubsection{Hidden symmetry in $\cD(C)[t]$ and in  $\cD(\mathcal{N}_{0})[t]$}
We   now use associative algebras, instead of Lie algebras, as hidden symmetries. This was discussed in Subsubsection~\ref{N513}.

We let $I=\mathcal{D}(C)[t]\,S_\kappa(t)$ be the left ideal of $\mathcal{D}(C)[t]$ generated by $\cfb(\kappa)$.
The normalizer $\Norm_{\mathcal{D}(C)[t]}(I)$ is a natural hidden symmetry for the left ideal $I$ in the sense that there is a $\C[t]$-linear action of the normalizer on the solution functor. 

We define a left ideal of $\cD(\mathcal{N}_{0})[t]$ by
\[J:=\left(\cD(\mathcal{N}_{0})[t]\right)H(t).\]
Since $r$ is invertible, $J=\left(\cD(\mathcal{N}_{0})[t]\right)rH(t)$. 
Combining this with the fact that  $\widetilde\pi(S_\kappa(t))=-rH(t)$, we see that the  algebra embedding $\widetilde{\pi}:
\cD(C)[t]\longrightarrow\cD(\mathcal{N}_{0})[t]$  maps the normalizer $\Norm_{\mathcal{D}(C)[t]}(I)$ into $\Norm_{\mathcal{D}(\mathcal{N}_0)[t]}(J)$. It also induces  a map from the hidden symmetry $\QNorm_{\mathcal{D}(C)[t]}(I)$ into the hidden symmetry $\QNorm_{\mathcal{D}(\mathcal{N}_0)[t]}(J)$.  
 \begin{remark*}
 We denote the Schwartz space of $C_{+}(\R)$ by $\mathcal{S}c_+$  and its  completion  by $\mathcal{S}c_+^{\dagger}$, see \cite{bernstein2026hydrogen}. The space $\mathcal{S}c_+^{\dagger}$ is naturally a module for the algebra $\cD(C)$.  For any fixed $\lambda\in \C$ we   extend the action of $\cD(C)$ on $\mathcal{S}c_+^{\dagger}$ to an action of $\cD(C)[t]$   by letting $t$ act via  multiplication by $\lambda$. We shall denote this $\cD(C)[t]$-module by $\mathcal{S}c_+^{\dagger}(\lambda)$. The $\C[t]$-module $\operatorname{Sol}_I(\mathcal{S}c_+^{\dagger}(\lambda))$  carries an action of $\QNorm_{\mathcal{D}(C)[t]}(I)$. As proven in \cite[Sec. 7]{bernstein2026hydrogen}, for the case of $\operatorname{dim}(\mathcal{V})=4$, $\operatorname{Sol}_I(\mathcal{S}c_+^{\dagger}(\lambda))$ is nonzero if and only if $\lambda$ belongs to the physical  spectrum of $H$, and for such $\lambda$ the space $\operatorname{Sol}_I(\mathcal{S}c_+^{\dagger}(\lambda))$ is canonically isomorphic to the   corresponding  space of physical solutions in the standard model. 
 \end{remark*}

\subsubsection{Hidden symmetries and the centralizer of $H$ }
In our model the Schr\"odinger family lives in $\mathcal{D}(C)[t]$, and, using $\widetilde{\pi}$, it can be realized in $\cD(\mathcal{N}_{0})[t]$. In the standard model in physics the big ambient algebra  is $\cD(\mathcal{N}_{0})$ which lacks the additional  parameter $t$.  The next proposition explains how we can  relate the $t$-dependent picture with  the $t$-independent picture.  

\begin{proposition*}
There is a canonical isomorphism  of complex algebras
\[\iota:\Cent_{\cD(\mathcal{N}_{0})}(H) \longrightarrow   \QNorm_{\mathcal{D}(\mathcal{N}_0)[t]}(J).\]
If $\Cent_{\cD(\mathcal{N}_{0})}(H)$ is equipped with the structure of a $\C[t]$-algebra in which $t$ acts via multiplication by  $H$, then $\iota$ is an isomorphism of $\C[t]$-algebras. 
Explicitly, the inclusion $\Cent_{\cD(\mathcal{N}_{0})}(H) \subset    \Norm_{\mathcal{D}(\mathcal{N}_0)[t]}(J)$   induces  $\iota$.
The   inverse  $\iota^{-1}$ is induced by the substitution map  
\[
 \epsilon:\cD(\mathcal{N}_{0})[t]\longrightarrow \cD(\mathcal{N}_{0}),\qquad
 \epsilon\left(\sum_{j=0}^m P_jt^j\right)
 =\sum_{j=0}^m P_jH^j.
\]

\end{proposition*}
    This follows from the very general proposition in Appendix~\ref{appen1}.

The above proposition shows that the hidden symmetry $\QNorm_{\mathcal{D}(\mathcal{N}_0)[t]}(J)$ of the left ideal $J$ generated by the characteristic Schr\"odinger family $H-t$ is isomorphic to the centralizer of $H$ in $\cD(\mathcal{N}_{0})$, which is the classical ambient space for hidden symmetries in the standard physical  model. 
    
\subsubsection{The family of Lie algebras in the centralizer of $H$}

Since $\gfb_n^{C}$ centralizes $S_0(t)$, it also centralizes $S_\kappa(t)=\kappa+S_0(t)$. Hence the family $\gfb_n^{C}$ from Theorem~\ref{s51} is a Lie subalgebra of
$\Norm_{\mathcal{D}(C)[t]}(I)$ (as  Lie algebras over $\C[t]$). By the previous two subsubsections, $\widetilde\pi$ maps $\gfb_n^{C}$ into $\Norm_{\mathcal{D}(\mathcal{N}_0)[t]}(J)$, and the restriction of $\epsilon$ to this normalizer is the projection onto $\QNorm_{\mathcal{D}(\mathcal{N}_0)[t]}(J)\cong\Cent_{\cD(\mathcal{N}_{0})}(H)$. Hence we obtain a morphism 
%$\widetilde{\pi}\left(\gfb_n^{C} \right)\cap I=\{0\}$ and hence
\[\epsilon\circ \widetilde{\pi}|_{\gfb_n^{C}}:\gfb_n^{C}\longrightarrow \Cent_{\cD(\mathcal{N}_{0})}(H)\]
of Lie algebras over $\C[t]$, where $t$ acts on the target by multiplication by $H$. This morphism is in fact an embedding. 
In particular  $\epsilon \left(\widetilde{\pi}\left(\gfb_n^{C} \right)\right)$ is a Lie subalgebra of
$\Cent_{\cD(\mathcal{N}_{0})}(H)$ that is isomorphic to the  hidden symmetry family $\gfb_n^{C}$. Under $\epsilon\circ \widetilde{\pi}$ the basis $B^C$ from Lemma~\ref{s512} goes into the usual infinitesimal rotations and   Runge--Lenz operators from physics.  Explicitly,  by a direct calculation 

\begin{align*}
   \epsilon \left(\widetilde{\pi}\left(L_{ij}\right)\right)&=\tau(e_i)\partial_{e_j}-\tau(e_j)\partial_{e_i},\\
   \epsilon \left(\widetilde{\pi}\left(R_i\right)\right)
    &=\sqrt{-1}\left(\tau(e_i)\Delta-\left(E_n+\frac{n-1}{2}\right)\partial_{e_i}+\frac{\kappa \tau(e_i)}{2r}\right),
\end{align*}
 where $E_n$ is the Euler vector field given by 
\[
   (E_n f)(v)
   =\left.\frac{d}{ds}\right|_{s=0}f(e^s v),
\]
for $f\in C^{\infty}(\mathcal{N})$ and $v\in \mathcal{N}$. For $n=2,3$, the resulting basis 
\[
   \{\epsilon \left(\widetilde{\pi}\left(L_{ij}\right)\right):1\le i<j\le n\}\cup\{\epsilon \left(\widetilde{\pi}\left(R_{i}\right)\right):1\le i\le n\}
\]
of $\epsilon \left(\widetilde{\pi}\left(\gfb_n^{C} \right)\right)$
is  the familiar basis for the algebraic families of complex Lie algebras that codify the  hidden symmetries  of the $n$-dimensional hydrogen atom in Euclidean space.  See \cite{MR3827131} for
the case of $n=2$, and \cite{HIGSON2022108586} for the case of  $n=3$. More generally, for every $n\geq2$,  the family of Lie algebras $\epsilon \left(\widetilde{\pi}\left(\gfb_n^{C} \right)\right)$ codifies  the   hidden symmetries  in Euclidean space.
For the Euclidean description in physics of the   real hidden symmetries of the $n$-dimensional hydrogen atom, for arbitrary $n$, see, for example,
\cite{SudarshanMukundaORaifeartaigh1965,GyorgyiRevai1965,
10.1063/1.524198}.

\appendix
\section{Some technicalities on normalizers and centralizers}\label{appen1}
In this appendix we prove two technical results about normalizers and centralizers that were used in the paper. 
\begin{lemma*}
Let $\fg$ be a Lie algebra over a commutative ring $R$ that is equipped with a $\fg$-invariant symmetric $R$-bilinear form $\beta:\fg\times \fg \longrightarrow R$. Let $X\in \fg$ be an element such that $\beta(X,X)\in R$ is not a zero-divisor. Then
\[\Norm_{\fg}(RX)={\Cent}_{\fg}(RX).\]
\end{lemma*}
\begin{proof}
    It is enough to show that $\Norm_{\fg}(RX)\subseteq {\Cent}_{\fg}(RX)$. Let $Y\in \Norm_{\fg}(RX)$. Then there exists $r\in R$ such that  $[Y,X]=rX$. It is enough to show that $r=0$.
    Note that 
    \[0=\beta([X,X],Y)=\beta(X,[X,Y])=-r\beta(X,X).\]
    Since   $\beta(X,X)$ is not a zero-divisor  we have $r=0$. 
\end{proof}

\begin{proposition*}
Let $D$ be a complex  associative algebra   and   $H$ an element of  $ D$.  Define a left ideal of $D[t]$ by $J:=D[t](H-t)$. There is a canonical isomorphism  of complex algebras
\[\iota:\Cent_{D}(H) \longrightarrow  \QNorm_{D[t]}(J).\]
If $\Cent_{D}(H)$ is equipped with the structure of a $\C[t]$-algebra in which $t$ acts via multiplication by  $H$, then  $\iota$ is   an isomorphism of  $\C[t]$-algebras. 

Explicitly, the inclusion $\Cent_{D}(H)\subseteq \Norm_{D[t]}(J)$   induces  $\iota$. 
The inverse  $\iota^{-1}:\QNorm_{D[t]}(J)\longrightarrow \Cent_{D}(H) $ is induced by the substitution map  
\[
 \epsilon:D[t]\longrightarrow D,\qquad
 \epsilon\left(\sum_{j=0}^m d_jt^j\right)
 =\sum_{j=0}^m d_jH^j.
\]

\end{proposition*}

\begin{proof}
Right division by $H-t$ implies that $D[t]=D\oplus J$. Hence  $\iota$, which is the inclusion $\Cent_{D}(H)\subseteq \Norm_{D[t]}(J)$   followed by the projection $ \Norm_{D[t]}(J)\longrightarrow  \QNorm_{D[t]}(J)$, is an embedding.  To see that $\iota$  is onto note that any  element of  $ \QNorm_{D[t]}(J)$ can be represented by $d+J$ for some $d\in D\cap \Norm_{D[t]}(J)$.  It is enough to show that $d\in\Cent_{D}(H)$.

Recall that any $X\in D[t]$ has a unique expression of the form $X=\sum X_it^i$ with $X_i\in D$. 
Since    $d\in \Norm_{D[t]}(J)\cap D$,  there exists $X=\sum X_it^i\in D[t]$ such that 
\[(H-t)d=X(H-t)=\sum X_it^i(H-t)=\sum X_iHt^i-\sum X_it^{i+1}.\]
Since the left hand side is a polynomial of degree at most one in $t$,  $X$ must be a constant polynomial in $t$, that is  $X=X_0\in D$. In particular,
\[Hd-dt=X_0H -X_0t,\]
and hence $X_0=d$ and $d\in \Cent_D(H)$.

 Since $\epsilon$ vanishes on $J$ it induces a well-defined map 
 \[\widetilde{\epsilon}:\QNorm_{D[t]}(J)\longrightarrow \Cent_D(H), \quad d+J\longmapsto \epsilon(d).\]
Since the    restriction of $\epsilon$ to $D$ is the identity map, for any $d\in \Cent_D(H)$,
\[\widetilde{\epsilon} (\iota(d))=\widetilde{\epsilon}\left(d+J \right)=\epsilon(d)=d.\]
 Hence $\widetilde{\epsilon}=\iota^{-1}$. Finally, for $d\in\Cent_D(H)$ we have $td-dH=d(t-H)\in J$, so $\iota$ is $\C[t]$-linear.    
\end{proof}

\begingroup
\sloppy
\printbibliography
\endgroup

\end{document}